\documentclass[11pt]{amsart}

\usepackage{amsmath,amssymb,amsthm}
\usepackage{url}

\numberwithin{equation}{section}
\newtheorem{theo}{\indent Theorem}[section]
\newtheorem{lemma}{\indent Lemma}[section]

\newtheorem{prop}{\indent Proposition}[section]

\renewcommand{\leq}{\leqslant}
\renewcommand{\geq}{\geqslant}

\begin{document}

\title{Rigidity and interior estimates for sum Hessian quotient equations with $k-\ell=3$}
\author{Changyu Ren}
\author{Yanglong Tu}
\thanks{The first author is supported by NSFC Grant Nos. 12571216 and 11871243.}

\begin{abstract}
Let $S_j^\alpha=\sigma_j+\alpha\sigma_{j-1}$, where $\alpha>0$ is constant.
We prove that if $1<\ell<k\leq n$ and $k-\ell=3$, then every convex entire
$C^2$ solution of $S_k^\alpha(D^2u)/S_\ell^\alpha(D^2u)=c>0$ is a quadratic
polynomial. No growth condition is imposed. When $k=n$, the conclusion holds
for every solution with $(\lambda(D^2u),\alpha)\in\Gamma_n^{n+1}$,
including solutions with a negative Hessian eigenvalue. When $k<n$, it holds
on the admissible branch under the lower bound
$D^2u\geq-\kappa I$, $\kappa<\alpha/(n-k+1)$.
\end{abstract}

\maketitle

\section{Introduction and main results}

Let $\sigma_j$ be the unnormalized elementary symmetric polynomial of
degree $j$. We use $\sigma_0=1$ and $\sigma_j=0$ outside the range of
degrees. For a real symmetric matrix, $\sigma_j$ is evaluated on its
eigenvalues. Let $1<\ell<k\leq n$ and $k-\ell=3$. We consider
\begin{equation}\label{eq1.1}
\frac{S_k^\alpha(D^2u)}{S_\ell^\alpha(D^2u)}=c,
\qquad
S_j^\alpha(D^2u)=\sigma_j(D^2u)+\alpha\sigma_{j-1}(D^2u),
\qquad \alpha,c>0.
\end{equation}
Both $\alpha$ and $c$ are constants. Write
\[
\Gamma_j^m=\{z\in\mathbb R^m:\sigma_i(z)>0,\ 1\leq i\leq j\}.
\]
A solution is called admissible if
$(\lambda(D^2u),\alpha)\in\Gamma_k^{n+1}$. Throughout, a convex solution
of \eqref{eq1.1} is understood to have positive denominator.
Its augmented spectrum is nonnegative, and the equation gives
$\sigma_k(\lambda(D^2u),\alpha)>0$. Hence it is admissible.

\begin{theo}\label{th1.1}
Every convex $C^2$ solution of \eqref{eq1.1} on $\mathbb R^n$
has the form
\begin{equation}\label{eq1.2}
u(x)=\tfrac12 x^TAx+b\cdot x+d,
\end{equation}
with $A$ constant and positive semidefinite. More generally, every
admissible entire $C^2$ solution is of the form \eqref{eq1.2}
in each of the following cases.
\begin{enumerate}
\item[(1)] $k<n$ and $D^2u\geq-\kappa I$ for some
$0\leq\kappa<\alpha/(n-k+1)$.
\item[(2)] $k=n$ and $\ell=n-3$, without an additional lower bound on
$D^2u$.
\end{enumerate}
In all cases $S_k^\alpha(A)=cS_\ell^\alpha(A)$, and every quadratic
polynomial with an admissible $A$ satisfying this identity solves the equation.
\end{theo}

\begin{theo}\label{th1.2}
Let $u\in C^2(B_1)$ solve \eqref{eq1.1} in the unit ball.
Under any of the hypotheses on the Hessian in Theorem~\ref{th1.1},
if $\sup_{B_1}|Du|\leq K$, then
\[
\sup_{B_{1/2}}|D^2u|\leq C.
\]
The constant depends only on $n,k,\ell,\alpha,c,K$ in the convex and
top-order cases. In the semiconvex case $k<n$ it also depends on $\kappa$.
\end{theo}

For example, the first top-order equation in this range is
$(\sigma_5+\alpha\sigma_4)/(\sigma_2+\alpha\sigma_1)=c$ in five
dimensions. More generally, when $k=n$, deleting all physical entries except
$\lambda_i$ from an augmented $\Gamma_n^{n+1}$ spectrum gives
$(\lambda_i,\alpha)\in\Gamma_1^2$. It follows that $\lambda_i>-\alpha$.
This bound permits the transformation below. It does not give a uniform
positive lower bound for $\lambda_i+\alpha$, and the proof includes the
case in which this last quantity tends to zero.

The top-order conclusion applies in particular on the physical branch
$\lambda(D^2u)\in\Gamma_{n-1}^n$ with positive denominator. The first
$n-1$ augmented symmetric functions are positive by expansion, and the
equation gives positivity of the $n$th. Conversely, deletion of the entry
$\alpha$ from a $\Gamma_n^{n+1}$ spectrum gives this physical condition.
The class contains nonconvex solutions for every prescribed $c>0$.
Indeed, fix $0<\varepsilon<\alpha$ and take
$A=\operatorname{diag}(T,\ldots,T,-\varepsilon)$. Then
\[
S_n^\alpha(A)
=T^{n-2}\bigl((\alpha-\varepsilon)T-(n-1)\alpha\varepsilon\bigr).
\]
At $T_0=(n-1)\alpha\varepsilon/(\alpha-\varepsilon)$ the numerator is zero,
whereas $A\in\Gamma_{n-1}^n$ for $T\geq T_0$ since
$T_0>(n-1)\varepsilon$. Its lower symmetric functions are positive by
\[
\sigma_j(A)=\binom{n-1}{j}T^j
-\varepsilon\binom{n-1}{j-1}T^{j-1},\qquad j\leq n-1.
\]
The quotient $S_n^\alpha/S_{n-3}^\alpha$ is continuous for $T\geq T_0$
and tends to infinity as $T\to\infty$. Thus some $T>T_0$ gives the
specified $c$ and an indefinite quadratic solution.

The rigidity question begins with the classical
J\"orgens--Calabi--Pogorelov theorem: an entire convex solution of the
Monge--Amp\`ere equation $\det D^2u=1$ is quadratic
\cite{Jorgens1954,Calabi1958,Pogorelov1972}.
Caffarelli and Li~\cite{CaffarelliLi2003} established an extension of
this theorem. For the $k$-Hessian equation $\sigma_k(D^2u)=1$,
Chang and Yuan~\cite{ChangYuan2010} proved rigidity for entire convex
solutions of the $\sigma_2$ equation without a growth condition.
Shankar and Yuan~\cite{ShankarYuan2022} extended growth-free rigidity
for the $\sigma_2$ equation to semiconvex entire solutions, using a
Legendre--Lewy transform and a weak Harnack estimate.
For $n\geq4$ and $3\leq k\leq n-1$, Zhou and
Zhu~\cite{ZhouZhu2026} proved that every convex entire $C^2$ solution
of $\sigma_k(D^2u)=c>0$ is quadratic, again without a growth
condition. These results concern a single Hessian polynomial,
whereas \eqref{eq1.1} is a quotient of two sums.
Li, Ren, and Wang~\cite{LiRenWang2016} proved that entire
$(k+1)$-convex solutions with quadratic growth are quadratic.
For the $\sigma_2$ equation, Chen and Xiang~\cite{ChenXiang2019}
obtained rigidity under quadratic growth and further Hessian
conditions. Zhang~\cite{Zhang2025} proved a corresponding result
for $2<k\leq n-1$ under semiconvexity and quadratic growth.
Warren~\cite{Warren2016} constructed nonpolynomial, nonconvex
entire elliptic solutions of $\sigma_k(D^2u)=1$ when $n\geq 2k-1$.
Further Liouville and rigidity results for Hessian equations under
growth or other structural hypotheses appear in
\cite{ChuDinew2023,Tu2024,Wang2026}.

For ordinary Hessian quotients, Bao, Chen, Guan, and
Ji~\cite{BaoChenGuanJi2003} studied entire convex solutions with a
determinant in the numerator. Cao and Jiang~\cite{CaoJiang2026}
obtained rigidity for strictly convex entire $C^2$ solutions of
$\sigma_n/\sigma_j=1$, $1\leq j<n$, without a growth hypothesis.
Lu and Sroka~\cite{LuSroka2026} proved growth-free rigidity for
semiconvex admissible entire solutions of $\sigma_2/\sigma_1=1$,
as well as a top-order strictly convex quotient case.
Qiu, Yan, Zhou, and Zhu~\cite{QiuYanZhouZhu2026} proved rigidity for
smooth admissible semiconvex entire solutions of the ordinary quotient
equation when the difference of the two degrees is one or two.
Mei and Yan~\cite{MeiYan2026} obtained further semiconvex quotient
rigidity under a quadratic growth condition.
For interior estimates of ordinary quotients, see
Lu~\cite{Lu2025}, Lu and Tsai~\cite{LuTsai2026}, and Qiu and
Yan~\cite{QiuYan2026}. Other interior and Pogorelov type estimates for
ordinary quotient equations appear in
\cite{ChenTuXiang2021,Mei2023,MeiYan2026,DongZhang2026,LiWu2026,LuYan2026}.
Related concavity inequalities for quotient operators were studied in
\cite{GuanSroka2026,Tsai2026}.
In particular, \cite[Remark~1.2]{QiuYan2026} records the obstruction
to interior estimates from a gradient bound alone at degree
differences of at least three.

For the sum Hessian equation, Liu and Ren~\cite{LiuRen2023} proved
Pogorelov estimates and rigidity results. Mei and Yan~\cite{MeiYan2026}
also obtained a growth-free convex rigidity consequence for
$\sigma_3+\sigma_2=c$. Ren and
Sun~\cite{RenSun2026} used the identity
\[
\sigma_j\bigl(D^2(u(x)+\tfrac12\alpha t^2)\bigr)
=\sigma_j\bigl(\lambda(D^2u),\alpha\bigr)
=S_j^\alpha(D^2u).
\]
The same identity realizes \eqref{eq1.1} as an ordinary
quotient in $n+1$ variables with one eigenvalue fixed at $\alpha$.
Even when $k=n$, the numerator in the lifted equation has degree one
less than the new dimension. Related work on sum Hessian equations
and Hessian-type combinations includes
\cite{LiRenWang2019,RenWang2025,LiRen2025,JinXu2026,DongXuZhang2026,LiangYanZhu2026,RenWangDirichlet2026}.
Ren and Wang~\cite{RenWang2026} treated sum Hessian quotients
evaluated on $(\Delta u)I-D^2u$.
Li and Liu~\cite{LiLiu2026a,LiLiu2026b} studied sum Hessian quotient
equations on Riemannian manifolds, and Xiang and
Xiong~\cite{XiangXiong2026} studied a class arising in conformal
geometry. Equation \eqref{eq1.1} uses $D^2u$ itself.
Related half-space Liouville theorems for Hessian quotients and sum
Hessian equations appear in \cite{JiaYangWang2026,JiaMa2025}.

The fixed positive entry $\alpha$ appears twice in the argument. It
removes the radial null direction from the Hessian of the quotient root
at bounded admissible spectra. When $\ell+1$ eigenvalues diverge,
the remaining augmented entries $z$ satisfy $\sigma_2(z)=0$. The
identity $\sigma_1(z)=|z|$ then gives strict negativity on tangent
directions that keep the last entry fixed. We prove the corresponding
estimate at all limiting spectra, including the additional one at
$k=n$. This gives a uniformly elliptic concave extension of the
transformed equation. Interior regularity on expanding balls proves
Theorem~\ref{th1.1}; a weak Harnack estimate on a fixed ball
proves Theorem~\ref{th1.2}.

\section{The shifted Legendre transform}\label{sec2}

Write $\lambda_1\ge\cdots\ge\lambda_n$ for the eigenvalues of $D^2u$.
We use $\kappa=0$ for convex solutions and $\kappa=\alpha$ when $k=n$ and only admissibility is assumed.
For $s>0$ with $s\kappa<1$, use the coordinates $y=x+sDu(x)$ and set
\[
 W_s(y)=\bigl(\tfrac12|x|^2+su(x)\bigr)^*(y),\qquad
 V_s(y)=\tfrac12|y|^2-W_s(y).
\]
For an entire solution the Hessian of $\tfrac12|x|^2+su$ is bounded below by $(1-s\kappa)I>0$.
Subtracting $y\cdot x$ therefore gives a coercive strictly convex function with a unique minimum for each $y$.
Thus $x\mapsto y$ is a global $C^1$ diffeomorphism.
On a ball the same calculation holds on its gradient image.
Differentiating the identity $DW_s(y)=x$ gives
\begin{equation}\label{eq2.1}
 D^2W_s=(I+sD^2u)^{-1},\qquad
 M=D^2V_s=I-D^2W_s,\qquad
 m_i=\frac{s\lambda_i}{1+s\lambda_i}.
\end{equation}
In particular, $-s\kappa/(1-s\kappa)\le m_i<1$.

The transformed equation can be written as a polynomial in $M$, up to and including the points where some $m_i=1$.
Define $p^s_j(M)$ as the coefficient of $t^j$ in
\[
 \frac{1+s\alpha t}{1+s\alpha}\det(I-M+tM),
 \qquad F_s(M)=p^s_k(M)-cs^3p^s_\ell(M).
\]
In an eigenbasis, $1-m_i+tm_i=(1+st\lambda_i)/(1+s\lambda_i)$.
Expansion of the product, using $k-\ell=3$, gives
\begin{equation}\label{eq2.2}
 F_s(M)=\frac{s^k\{S_k^\alpha(\lambda)-cS_\ell^\alpha(\lambda)\}}
 {(1+s\alpha)\prod_i(1+s\lambda_i)}.
\end{equation}
We use the polynomial itself even when some $m_i$ are negative.
The inner product on $\operatorname{Sym}(n)$ is $B:C=\operatorname{tr}(BC)$ and $|B|^2=B:B$.

\begin{lemma}\label{lem2.1}
For $0\le q<p\le m$, $p\ge2$, the Hessian of $(\sigma_p/\sigma_q)^{1/(p-q)}$ on $\Gamma_p^m$, as a function of the entries of the eigenvalue vector, is negative definite transverse to the radial direction.
In particular, its restriction to a slice on which one coordinate is fixed at $\alpha>0$ has negative definite Hessian.
\end{lemma}
\begin{proof}
We recall that deleting any entry from a vector in $\Gamma_j$ leaves a vector in $\Gamma_{j-1}$, and that the Hessian quotient is elliptic and its degree-one root is concave on the admissible cone~\cite{CNS1985}.
For strictness, let $r_j=\sigma_j/\sigma_{j-1}$.
Direct differentiation of $r_2=(\sigma_1-|z|^2/\sigma_1)/2$ gives
\[
 D^2r_2(z)[v,v]=-\frac1{\sigma_1(z)}
 \left|v-\frac{\sum_i v_i}{\sigma_1(z)}z\right|^2.
\]
For $j\ge3$, expansion at entry $i$ and counting the $j$ factors in each monomial of $\sigma_j$ give
\[
 jr_j(z)=\sum_i\frac{z_i r_{j-1}(z\mid i)}{z_i+r_{j-1}(z\mid i)}.
\]
Indeed, the summand is $z_i\sigma_{j-1}(z\mid i)/\sigma_{j-1}(z)$.
Put $b=r_{j-1}(z\mid i)>0$ and $a=z_i$.
The denominator $a+b=\sigma_{j-1}(z)/\sigma_{j-2}(z\mid i)$ is positive even when $a<0$.
The derivative in $b$ of $ab/(a+b)$ is $a^2/(a+b)^2$, and its Hessian on $(v_i,b')$ is $-2(bv_i-ab')^2/(a+b)^3$.
The chain rule and induction thus give $D^2r_j[v,v]\le0$.
For equality, choose an $i$ with $a\ne0$.
The induction hypothesis forces $v\mid i=\tau(z\mid i)$, whence $b'=\tau b$ by homogeneity.
Vanishing of the displayed square gives $v_i=\tau z_i$.
This proves the assertion for $r_j$.
Finally, the quotient root is the geometric mean of $r_{q+1},\ldots,r_p$.
This mean is concave on the positive orthant, and all its partial derivatives are positive.
Its Hessian along a line in $z$ is at most the sum of these partial derivatives times the respective second derivatives; the term for $r_p$ is strictly negative in every nonradial direction.
A physical variation with last coordinate zero cannot be a nonzero radial variation when the last coordinate of $z$ equals $\alpha$.
\end{proof}

\section{The linearization at the limiting spectra}\label{sec3}

We use $\sigma_j=0$ for $j<0$ or $j$ greater than the number of entries, and $\sigma_0=1$.
If $y$ is a vector, $y\mid i$ means that its $i$th entry is deleted.
Throughout this section $k=\ell+3$.
We allow either a nonnegative physical Hessian, or an augmented spectrum in $\Gamma_k^{n+1}$ with all physical eigenvalues at least $-\kappa$.
In the latter case we assume $\kappa<\alpha/(n-k+1)$ when $k<n$, and take $\kappa=\alpha$ when $k=n$.
This last lower bound follows from admissibility itself.
Indeed, deleting from $(\lambda,\alpha)\in\Gamma_n^{n+1}$ the $n-1$ physical entries other than $\lambda_i$ gives $(\lambda_i,\alpha)\in\Gamma_1^2$, so $\lambda_i>-\alpha$ for each $i$.
In the convex case take $\kappa=0$.
The augmented spectrum then lies in $\Gamma_k^{n+1}$ because its entries are nonnegative and $S_k^\alpha=cS_\ell^\alpha>0$.

Fix $s>0$ such that $s\kappa<1$ and write $m_i=s\lambda_i/(1+s\lambda_i)$.
Let $K_s$ be the closure in $\operatorname{Sym}(n)$ of the transformed admissible exact level with $\lambda_i>-\kappa$.
The graph eigenvalues belong to $[-s\kappa/(1-s\kappa),1]$, so this closure is compact.
A finite admissible exact spectrum with some $\lambda_i=-\kappa$ also belongs to the closure.
Indeed, there is a physical entry strictly above $-\kappa$, since otherwise the augmented spectrum has at most one positive entry.
Increase all entries at the lower bound and adjust the chosen entry by the implicit function theorem.
The derivative in that entry is positive by strict ellipticity of $\sigma_k/\sigma_\ell$ on $\Gamma_k^{n+1}$.

\begin{lemma}\label{lem3.1}
Take a sequence of finite admissible exact spectra.
After ordering the physical entries and passing to a subsequence, let $a$ denote the number of physical eigenvalues tending to $+\infty$, and let $L$ denote the limits of the remaining ones.
Set $z=(L,\alpha)$.
There are three possibilities:
\begin{enumerate}
 \item If $0\le a\le\ell$, then $z\in\Gamma_{k-a}^{n+1-a}$ and $\sigma_{k-a}(z)=c\sigma_{\ell-a}(z)$.
 \item If $a=\ell+1$, then $\sigma_2(z)=0$ and $\sigma_1(z)=|z|\ge\alpha$. For a nonnegative physical spectrum this forces $L=0$.
 \item The remaining possibility requires $k=n$ and $a=k-1$. There is a single finite physical eigenvalue, whose limit is $-\alpha$.
\end{enumerate}
\end{lemma}
\begin{proof}
First $a<k$.
Otherwise $\lambda_k\to+\infty$.
The unnormalized $\sigma_k(\lambda,\alpha)$ contains the positive product $\lambda_1\cdots\lambda_k$.
Every negative monomial is bounded in absolute value by $C\lambda_1\cdots\lambda_{k-1}$, since at least one of its factors is negative and all such factors are bounded.
Also $0<\sigma_\ell(\lambda,\alpha)\le C\lambda_1\cdots\lambda_\ell$ for all sufficiently late indices.
Consequently $\sigma_k/\sigma_\ell\ge C^{-1}(1-o(1))\lambda_{\ell+1}\cdots\lambda_k\to\infty$, in contradiction with the equation.

At a finite point of the sequence write $r_i=1/\lambda_i$ for $1\le i\le a$, and temporarily use $L$ also for the vector of remaining physical entries before passage to the limit.
Dividing the equation by $\lambda_1\cdots\lambda_a$ gives the polynomial identity
\begin{equation}\label{eq3.1}
 P(r,L)=\sum_{j=0}^a\sigma_j(r)
 \bigl\{\sigma_{k-a+j}(L,\alpha)-c\sigma_{\ell-a+j}(L,\alpha)\bigr\}=0.
\end{equation}
Here the $j$ large entries omitted from a monomial yield their reciprocals after division.
This identity is valid with the empty product equal to one when $a=0$.

Suppose $a\le\ell$.
We justify that the finite limit lies in the open reduced cone.
On $\Gamma_t$ the quotient $\sigma_t/\sigma_b$ is strictly elliptic for $0\le b<t$.
For $b\ge1$, differentiation in coordinate $i$ gives
\[
 \sigma_{t-1}(y\mid i)\sigma_b(y)-\sigma_t(y)\sigma_{b-1}(y\mid i)>0.
\]
The deletion property gives $y\mid i\in\Gamma_{t-1}$, so dividing this inequality yields
$\sigma_{t-1}(y\mid i)/\sigma_{b-1}(y\mid i)>\sigma_t(y)/\sigma_b(y)$.
Delete all $a$ selected physical entries in turn.
At every finite point $y=(L,\alpha)$ belongs to $\Gamma_{k-a}$ and satisfies $\sigma_{k-a}(y)/\sigma_{\ell-a}(y)\ge c$.
Writing $p=k-a$ and $q=\ell-a$, the Newton--Maclaurin inequality yields
\[
 \frac{\sigma_p(y)}{\sigma_q(y)}
 \le C(n,k,\ell)\,\sigma_p(y)^{(p-q)/p}.
\]
For $q=0$ this is an equality with constant one.
Thus $\sigma_p(y)$ has a positive lower bound, as do the lower symmetric functions by the same inequalities.
The limit $z$ lies in $\Gamma_p$, and \eqref{eq3.1} at $r=0$ proves the first conclusion.

For $a=\ell+1$, deletion at every finite point gives $(L,\alpha)\in\Gamma_2$.
Its limit lies in the closure of this cone, and \eqref{eq3.1} gives $\sigma_2(z)=0$.
Since $2\sigma_2(z)=\sigma_1(z)^2-|z|^2$ and the last entry of $z$ is $\alpha>0$, it follows that $\sigma_1(z)=|z|\ge\alpha$.
If $z$ is nonnegative, every product $\alpha L_i$ in $\sigma_2(z)$ is nonnegative, hence each is zero.

The only larger value still possible is $a=k-1$.
In this case \eqref{eq3.1} gives $\sigma_1(z)=0$.
If $k<n$, this contradicts $\sigma_1(z)\ge\alpha-(n-k+1)\kappa>0$.
If $k=n$, the one remaining physical entry must equal $-\alpha$ in the limit.
\end{proof}

\begin{lemma}\label{lem3.2}
At any limiting spectrum in Lemma~\ref{lem3.1}, the finite-slot derivatives $P_{L_i}(0,L)$ are positive, the reciprocal-slot derivatives $P_{r_i}(0,L)$ are negative, and $P_{L_iL_j}(0,L)>0$ for distinct finite physical indices.
In particular, for each fixed $s>0$ as above, $DF_s$ is positive definite on $K_s$, with uniform upper and positive lower eigenvalue bounds on this compact set.
\end{lemma}
\begin{proof}
In the regular case $a\le\ell$, use $p=k-a$ and $q=\ell-a$.
Then
\[
 P_{L_i}=\sigma_{p-1}(z\mid i)-c\sigma_{q-1}(z\mid i)>0
\]
at $r=0$, by ellipticity at $\sigma_p(z)/\sigma_q(z)=c$.
For two distinct finite physical indices the mixed derivative is
\[
 P_{L_iL_j}=\sigma_{p-2}(z\mid i,j)-c\sigma_{q-2}(z\mid i,j).
\]
When $q\ge2$, deleting first $i$ and then $j$ strictly increases the reduced quotient at each step, as shown in Lemma~\ref{lem3.1}.
When $q=0$ or $1$, the second term vanishes and deletion from $\Gamma_p$ gives strict positivity of the first.
The reciprocal-slot derivative is
\begin{equation}\label{eq3.2}
 P_{r_i}=\sigma_{p+1}(z)-c\sigma_{q+1}(z)<0.
\end{equation}
Indeed $\sigma_{q+1}(z)>0$.
If $\sigma_{p+1}(z)>0$, the strict decrease of the unnormalized successive ratios, by Newton's inequalities, gives $\sigma_{p+1}/\sigma_p<\sigma_{q+1}/\sigma_q$.
If $\sigma_{p+1}(z)\le0$, the sign follows immediately.

For $a=\ell+1$, \eqref{eq3.1} and the second case of Lemma~\ref{lem3.1} give
\[
 P_{L_i}=|z|-L_i>0,\qquad
 P_{L_iL_j}=1\quad(i\ne j),\qquad
 P_{r_i}=\sigma_3(z)-c<0.
\]
The strict inequality in the first formula uses the fixed positive entry $\alpha$, so $|z|>|L_i|$.
Newton's identity gives $3\sigma_3(z)=\sum_jz_j^3-|z|^3\le0$, since $\sigma_1(z)=|z|$ and $\sigma_2(z)=0$.
Indeed $\sum_jz_j^3\le(\max_jz_j)|z|^2\le|z|^3$, including when some entries are negative.
If $Z$ is a physical variation of $L$ tangent to the reduced level, then $|z|\sum_iZ_i=L\cdot Z$.
It follows that
\begin{equation}\label{eq3.3}
 D^2_{LL}P[Z,Z]=\left(\sum_iZ_i\right)^2-|Z|^2
 \le-\frac{\alpha^2}{|z|^2}|Z|^2.
\end{equation}
In the last case $k=n$, $a=k-1$, the finite block is a scalar and $z=(-\alpha,\alpha)$.
Formula \eqref{eq3.1} gives $P_L=1$ and $P_{r_i}=\sigma_2(z)=-\alpha^2$.
There are no distinct finite physical indices in this case.

To pass from these derivatives to the linearization in the graph coordinates, take a diagonal point of $K_s$ with $a$ entries equal to one.
The finite admissible spectra approaching this point are precisely of the type used in Lemma~\ref{lem3.1}.
Near the point use the identities
\[
 r_i=\frac{s(1-m_i)}{m_i}\quad(i\le a),\qquad
 L_i=\frac{m_i}{s(1-m_i)}\quad(i>a),
\]
where in the second formula the finite entries are indexed by their original physical indices.
The transformed equation satisfies
\begin{equation}\label{eq3.4}
 F_s(\operatorname{diag}m)=\frac{s^{k-a}}{1+s\alpha}
 \prod_{i\le a}m_i\prod_{i>a}(1-m_i)P(r,L).
\end{equation}
This follows by substituting $1-m_i=(1+s\lambda_i)^{-1}$ and continues smoothly across $m_i=1$ for $i\le a$.
The prefactor is positive at the point.
On $P=0$ the derivative of the prefactor drops out.
The derivatives of $r_i$ and $L_i$ with respect to their corresponding $m_i$ are respectively $-s/m_i^2$ and $1/[s(1-m_i)^2]$.
All eigenvalue derivatives of $F_s$ are therefore strictly positive, including at a saturated coordinate.
The matrix derivative has these diagonal entries in a principal frame, also at repeated eigenvalues by smoothness and orthogonal invariance.
Continuity and compactness give the uniform bounds for fixed $s$.
\end{proof}

\section{Tangential curvature after a small shift}\label{sec4}

\begin{lemma}\label{lem4.1}
Under the hypotheses of the preceding section, there exists $s_0>0$ such
that, for every $0<s<s_0$, every $M$ in the compactified admissible level,
and every nonzero symmetric matrix $\Xi$,
\[
  DF_s(M):\Xi=0 \quad\Longrightarrow\quad
  D^2F_s(M)[\Xi,\Xi]<0.
\]
The choice of $s_0$ depends only on the parameters of the equation and the
prescribed lower bound for $D^2u$. When $k=n$, admissibility supplies the
latter bound.
\end{lemma}

\begin{proof}
Suppose the conclusion fails for a sequence $s\downarrow0$. For each such
$s$, choose a point on the compactified level and a unit tangent matrix at
which the second derivative is nonnegative. The gradient $DF_s$ is positive
definite on this level. Consequently, when the point is approximated by
finite admissible level points, the tangent matrix can be projected
orthogonally onto the corresponding tangent spaces and then normalized.
By continuity, the approximants can be chosen so that
\begin{equation}\label{eq4.1}
  DF_s(M):\Xi=0,\qquad |\Xi|=1,\qquad
  D^2F_s(M)[\Xi,\Xi]\geq -s^{k+4}.
\end{equation}
Here and below, $|\Xi|$ is the Frobenius norm. Diagonalize $M$ and pass
to a subsequence on which the first $a$ physical eigenvalues tend to
$+\infty$ and the other eigenvalues tend to a finite vector $L^0$. The
lower bound for the physical eigenvalues rules out divergence to
$-\infty$. Constants in this contradiction argument may depend on $L^0$,
but are independent of the index along the chosen subsequence.

Recall the polynomial $P(r,L)$ of the preceding section. Its variables are
$r_i=1/\lambda_i$ for $i\leq a$ and $L_i=\lambda_i$ for $i>a$. In diagonal
graph coordinates $m_i=s\lambda_i/(1+s\lambda_i)$,
\begin{equation}\label{eq4.2}
  F_s(M)=wP(r,L),\qquad
  w=\frac{s^{k-a}}{1+s\alpha}
       \prod_{i\leq a}m_i\prod_{i>a}(1-m_i)>0.
\end{equation}
For a diagonal variation with entries $\xi_i$, set
$U_i=(dr_i/dm_i)\xi_i$ and $Z_i=(dL_i/dm_i)\xi_i$ in the respective
blocks. The tangency condition is $P_r\cdot U+P_L\cdot Z=0$.
In fact, $P=0$ on the level, so $dF_s=w\,dP$ there. On a tangent
direction both terms involving a derivative of $w$ vanish in
$d^2(wP)$. Since
\[
  r_i=\frac{s}{m_i}-s,\qquad
  L_i=\frac{m_i}{s(1-m_i)},
\]
the chain rule gives the following identity for the diagonal part
$\Xi_{\mathrm d}$ of a tangent matrix:
\begin{equation}\label{eq4.3}
  \frac{D^2F_s(M)[\Xi_{\mathrm d},\Xi_{\mathrm d}]}{w}
  =D^2P[(U,Z),(U,Z)]
   +2\sum_{i\leq a}\frac{P_{r_i}}{s+r_i}U_i^2
   +2s\sum_{i>a}\frac{P_{L_i}}{1+sL_i}Z_i^2.
\end{equation}
For instance,
$r_i''/(r_i')^2=2/(s+r_i)$ and
$L_i''/(L_i')^2=2s/(1+sL_i)$.

We first control the Hessian of $P$ under the tangent constraint. If
$a\leq\ell$, put $p=k-a$, $q=\ell-a$, and
$B(L)=S_p^\alpha(L)-cS_q^\alpha(L)$. At the limit,
$B(L^0)=0$, $S_q^\alpha(L^0)>0$, and $(L^0,\alpha)\in\Gamma_p$.
On a vector $Z$ tangent to $B=0$, differentiation of
\[
  B=S_q^\alpha
       \left[\left\{(S_p^\alpha/S_q^\alpha)^{1/3}\right\}^3-c\right]
\]
shows that its Hessian is the Hessian of the quotient root multiplied
by $3c^{2/3}S_q^\alpha(L^0)$. The strict concavity of the root on the
slice with fixed last entry therefore gives strict negativity on this
tangent space. Moreover, $DB\neq0$ by ellipticity. Decompose $Z$ into
the component tangent to $B=0$ and the component parallel to $DB$, and
absorb the cross term by Young's inequality. This yields constants
$b,C>0$ such that, at $L^0$,
\[
  D^2B[Z,Z]\leq -b|Z|^2+C|DB\cdot Z|^2.
\]
Now $P_L\to DB$, $P_{LL}\to D^2B$, and $P_r$ stays bounded. Hence the
tangent relation gives $|DB\cdot Z|\leq C|U|+o(1)|Z|$. All mixed
derivatives of the polynomial $P$ are bounded near $(0,L^0)$. After
absorbing its $U,Z$ cross terms once more, we obtain
\begin{equation}\label{eq4.4}
  D^2P[(U,Z),(U,Z)]\leq -b_1|Z|^2+C_1|U|^2.
\end{equation}

If $a=\ell+1$, then $P(0,L)=\sigma_2(L,\alpha)$. At
$z=(L^0,\alpha)$ one has $\sigma_2(z)=0$ and
$\sigma_1(z)=|z|$, with $|z|\geq\alpha>0$. Thus
\[
  P_L(0,L^0)\cdot Z=|z|\sum_{i>a}Z_i-L^0\cdot Z.
\]
On its kernel the limiting Hessian equals
\[
  \left(\sum_{i>a}Z_i\right)^2-|Z|^2
  \leq\left(\frac{|L^0|^2}{|z|^2}-1\right)|Z|^2
  =-\frac{\alpha^2}{|z|^2}|Z|^2.
\]
The linear form is nonzero because $|z|>L_i^0$ for each $i$. The
preceding decomposition into tangent and normal components and the
boundedness of the remaining derivatives give
\eqref{eq4.4} also in this case. This calculation
allows the finite coordinates to have either sign.

The remaining possibility is $a=k-1$ at $k=n$. There is one finite
coordinate and $P(0,L)=L+\alpha$, so $L^0=-\alpha$ and $P_L\to1$.
The tangent relation gives $|Z|\leq C|U|$. Since $D^2P$ stays bounded,
it is bounded above on tangent vectors by $C'|U|^2$, which also gives
\eqref{eq4.4} upon increasing $C_1$. In
particular, this endpoint requires no strict concavity in a
one-dimensional finite block.

For all these possibilities, $P_{r_i}$ tends to a strictly negative
number whenever $i\leq a$. Thus the second term on the right of
\eqref{eq4.3} absorbs $C_1|U|^2$ with a
coefficient tending to $+\infty$, since
$\max_{i\leq a}(s+r_i)\to0$ if $a>0$. The last term has absolute value
at most $Cs|Z|^2$. Together with
\eqref{eq4.4}, this bounds the right side of
\eqref{eq4.3} by
$-b_2(|U|^2+|Z|^2)$. If $a=0$, only the finite block is present and the
same conclusion follows directly. Finally,
\[
  |dr_i/dm_i|=\frac{(s+r_i)^2}{s}\geq s,
  \qquad
  |dL_i/dm_i|=\frac{(1+sL_i)^2}{s}\geq(2s)^{-1}
\]
for all sufficiently small $s$ along this subsequence. It follows that
\begin{equation}\label{eq4.5}
  \frac{D^2F_s(M)[\Xi_{\mathrm d},\Xi_{\mathrm d}]}{w}
  \leq -b_3s^2|\Xi_{\mathrm d}|^2.
\end{equation}

It remains to treat an off-diagonal variation, since positivity of the
gradient and negativity of the diagonal tangent Hessian alone do not
give the required matrix inequality. Write $F_i=\partial F_s/\partial
m_i$ at the diagonal matrix. The spectral second derivative formula is
\begin{equation}\label{eq4.6}
  D^2F_s(M)[\Xi,\Xi]
  =D^2F_s(M)[\Xi_{\mathrm d},\Xi_{\mathrm d}]
   +2\sum_{i<j}\frac{F_i-F_j}{m_i-m_j}\Xi_{ij}^2.
\end{equation}
It follows by twice differentiating the eigenvalues at a simple
spectrum. The quotients at coincident eigenvalues are their continuous
limits, since $F_s$ is a symmetric polynomial in the eigenvalues. On
the level, \eqref{eq4.2} gives
\[
  \frac{F_i}{w}=\begin{cases}
    (s+r_i)^2(-P_{r_i})/s,&i\leq a,\\
    (1+sL_i)^2P_{L_i}/s,&i>a.
  \end{cases}
\]
The factor $w$ is the same for every $i$ at the point under
consideration.

For $i,j>a$, symmetry and separate affinity of $P$ in the finite
coordinates give
$P_{L_i}-P_{L_j}=-(L_i-L_j)P_{L_iL_j}$.
Hence, using
$m_i-m_j=s(L_i-L_j)/[(1+sL_i)(1+sL_j)]$,
\begin{align*}
  \frac{F_i-F_j}{w(m_i-m_j)}
  ={}&-\frac{(1+sL_i)(1+sL_j)^3}{s^2}P_{L_iL_j}\\
     &+\frac{(1+sL_i)(1+sL_j)}{s}
        (2+sL_i+sL_j)P_{L_i}.
\end{align*}
The limiting mixed derivative is positive. For $a=\ell+1$ it is $1$.
For $a\leq\ell$ it is
$S_{p-2}^\alpha(L^0\mid i,j)-cS_{q-2}^\alpha(L^0\mid i,j)$, where
the vertical bar denotes deletion of the indicated physical
coordinates. For $q\leq1$, the subtracted term vanishes and the first
is positive by deletion from $\Gamma_p$. For $q\geq2$, ellipticity of
$\sigma_p/\sigma_q$ at $(L^0,\alpha)$ gives, after one deletion, a
quotient $\sigma_{p-1}/\sigma_{q-1}>c$. Applying ellipticity to this
last quotient after deleting the second coordinate gives
$\sigma_{p-2}/\sigma_{q-2}>c$. This proves the sign also for $q=2$,
where the final denominator is $\sigma_0=1$. At $a=k-1$, $k=n$, there
is no pair of finite coordinates. The displayed graph quotient is
therefore at most $-b_4/s^2$ whenever such a pair exists.

For $i,j\leq a$, write $D_i=-P_{r_i}$. These numbers are bounded below
by a positive constant. Since
$D_i-D_j=(r_i-r_j)P_{r_ir_j}$ and
$m_i-m_j=-s(r_i-r_j)/[(s+r_i)(s+r_j)]$, we get
\[
  \frac{F_i-F_j}{w(m_i-m_j)}
  =-\frac{(s+r_i)(s+r_j)}{s^2}
    \left[(2s+r_i+r_j)D_i+(s+r_j)^2P_{r_ir_j}\right].
\]
The second term in brackets is $o(2s+r_i+r_j)$ because
$P_{r_ir_j}$ stays bounded and $s+r_j\to0$. Since
$(s+r_i)(s+r_j)\geq s^2$, this quotient is at most $-b_5s$.
Both within-block formulas extend through a repeated eigenvalue: the
displayed differences are algebraically divisible by the difference
of the two coordinates. Equivalently, one may split the equal pair to
first order in opposite directions, which is tangent to the level by
symmetry. The derivatives of the factor $w$ then make no contribution
to the limiting quotient.

Finally, if $i\leq a<j$, then $m_i>m_j$ for all sufficiently late
indices. The first slope $F_i/w$ is $o(1/s)$, whereas $F_j/w\geq b_6/s$
by the strictly positive limit of $P_{L_j}$. Since $m_i-m_j\leq2$,
the corresponding difference quotient, after division by $w$, is at
most $-b_7/s$.

The diagonal part of a tangent matrix is itself tangent, since the
gradient at a diagonal matrix is diagonal. Equations
\eqref{eq4.5} and
\eqref{eq4.6} now give
$D^2F_s(M)[\Xi,\Xi]\leq-b_8ws^2|\Xi|^2$. Each divergent physical
eigenvalue is eventually at least $1$, so $m_i\geq s/(1+s)$ for
$i\leq a$. Each finite coordinate satisfies
$1-m_i=(1+sL_i)^{-1}\to1$. Therefore
\eqref{eq4.2} gives $w\geq b_9s^k$. The
resulting upper bound $-b_{10}s^{k+2}$ for the unit tangent matrix
contradicts \eqref{eq4.1}. This proves the lemma.
\end{proof}

\section{A concave extension and the two estimates}

\begin{prop}\label{prop5.1}
For each sufficiently small fixed $s>0$ there is a concave, uniformly elliptic function
$\mathcal H_s$ on $\operatorname{Sym}(n)$ that vanishes on $K_s$.
Its ellipticity constants depend only on $n,k,\ell,\alpha,c,\kappa,s$.
\end{prop}

\begin{proof}
Write $m_-=-s\kappa/(1-s\kappa)$ and
\[
 \mathcal D=\{M\in\operatorname{Sym}(n):m_-I<M<I\}.
\]
For $M$ in this open convex set, the physical Hessian is
$s^{-1}((I-M)^{-1}-I)$. Let $\mathcal O$ consist of those $M\in\mathcal D$
whose physical spectrum is admissible after augmentation and for which the
quotient in \eqref{eq1.1} is strictly larger than $c$. Set
$\mathcal C=\overline{\mathcal O}$. The inverse map preserves the matrix order.
Indeed, $M_1\leq M_2<I$ implies
$(I-M_1)^{-1}\leq(I-M_2)^{-1}$. Addition of a positive semidefinite matrix
preserves $\Gamma_k$ and increases the quotient weakly. Hence, given
$M_1,M_2\in\mathcal O$, both can be joined within $\mathcal O$ by increasing
straight segments to the same $tI$ for
$\max\{\lambda_{\max}(M_1),\lambda_{\max}(M_2)\}<t<1$.
Thus $\mathcal C$ is connected.

Within $\mathcal D$, a boundary point of $\mathcal O$ is an admissible point
with quotient $c$. To see this, take a sequence in $\mathcal O$ converging to
a point of $\mathcal D$. Its physical Hessians are bounded, and the
Newton--Maclaurin inequality gives
\[
 c<\frac{\sigma_k(\lambda,\alpha)}{\sigma_\ell(\lambda,\alpha)}
 \leq C(n,k,\ell)\,\sigma_k(\lambda,\alpha)^{3/k}.
\]
The augmented limit stays in $\Gamma_k$ and the quotient is continuous
there. Conversely, every interior admissible level point is approached from
$\mathcal O$ by adding a small multiple of $I$ to $M$. In particular,
$K_s\subset\mathcal C$.

We show that $\mathcal C$ is locally convex in the full matrix space. For
$Y\in\mathcal C\setminus K_s$, choose a ball $B$ about $Y$ disjoint from
$K_s$. The set $\mathcal O$ is relatively open and relatively closed in
$B\cap\mathcal D$ by the preceding boundary description. Since this
intersection is convex and meets $\mathcal O$, it is contained in
$\mathcal O$. Thus near $Y$ the set $\mathcal C$ agrees with
$\overline{\mathcal D}$.

Now let $Y\in K_s$. By Lemmas~\ref{lem3.2} and
\ref{lem4.1}, $DF_s(Y)\neq0$ and $D^2F_s(Y)$ is negative definite on
the kernel of $DF_s(Y)$. It follows that for a sufficiently large $B_0>0$,
\[
 D^2F_s(Y)[Z,Z]-2B_0\bigl(DF_s(Y):Z\bigr)^2<0 \qquad (Z\neq0).
\]
Indeed, the tangent component gives a negative multiple of its squared
norm. Young's inequality absorbs the mixed term, leaving a bounded multiple
of the squared normal component to be absorbed by $B_0$. Since $F_s(Y)=0$,
the displayed form is the Hessian at $Y$ of $F_s-B_0F_s^2$. On a small ball
$B$ about $Y$ this function is concave and has the sign of $F_s$. Thus
$B\cap\mathcal D\cap\{F_s>0\}$ is convex. It meets $\mathcal O$, and the
latter is relatively open and closed there, so the two sets agree inside $B$.
More explicitly, any path from an admissible point with positive $F_s$ to
another branch would meet the boundary of $\mathcal O$ in $\mathcal D$,
where $F_s=0$. Every point of
$B\cap\overline{\mathcal D}\cap\{F_s\geq0\}$ can be approached along a
segment to a point of $B\cap\mathcal O$. The interior of that segment belongs
to $\mathcal D$ and has $F_s-B_0F_s^2>0$ by concavity. It follows that
$\mathcal C$ is locally the intersection of two convex sets also at $Y$.

The Tietze--Nakajima theorem \cite{BjorndahlKarshon2010} implies that the
closed, connected, locally convex set $\mathcal C$ is convex. For $Y\in K_s$
and $M\in\mathcal C$, the segment $Y+t(M-Y)$ stays in $\mathcal C$.
Differentiating $F_s(Y+t(M-Y))\geq0$ at $t=0$ gives
$DF_s(Y):(M-Y)\geq0$. Consequently,
\[
 \mathcal H_s(M)=\inf_{Y\in K_s}DF_s(Y):(M-Y),
 \qquad M\in\operatorname{Sym}(n),
\]
is concave and equals zero on $K_s$ (use $Y=M$ for the reverse inequality).
Write $\lambda_s I\leq DF_s(Y)\leq\Lambda_s I$ on $K_s$, as furnished by
Lemma~\ref{lem3.2}. Taking infima in the two inequalities for
each affine function yields
\[
 \lambda_s\operatorname{tr}E\leq
 \mathcal H_s(M+E)-\mathcal H_s(M)
 \leq\Lambda_s\operatorname{tr}E,\qquad E\geq0.
\]
This proves the claim.
\end{proof}

\begin{proof}[Proof of Theorem~\ref{th1.1}]
Fix $s$ as in Proposition~\ref{prop5.1}. By
\eqref{eq2.1}, $m_-I\leq D^2V_s<I$ on $\mathbb R^n$ and
$\mathcal H_s(D^2V_s)=0$. Subtract the tangent plane of $V_s$ at the origin
and apply the interior Evans--Krylov estimate for concave uniformly elliptic
equations \cite{CaffarelliSilvestre2010} to
\[
 R^{-2}\bigl(V_s(Ry)-V_s(0)-R\,DV_s(0)\cdot y\bigr)
\]
on $B_1$. This function has a uniform supremum bound by the Hessian bound.
The constant term of the operator is fixed (equivalently, subtract a
quadratic with Hessian in $K_s$ to arrange an operator vanishing at zero).
For some $\gamma\in(0,1)$ this gives
\[
 |D^2V_s(y)-D^2V_s(z)|\leq C R^{-\gamma}|y-z|^\gamma,
 \qquad y,z\in B_{R/2}.
\]
Fix $y,z$ and let $R\to\infty$. Hence $D^2V_s$ is constant. Its eigenvalues
are strictly less than one at every finite point; inverting
\eqref{eq2.1} shows that $D^2u$ is constant. Integration twice
gives \eqref{eq1.2}, and substitution gives the equation for $A$.
\end{proof}

\begin{proof}[Proof of Theorem~\ref{th1.2}]
Fix $x_0\in B_{1/2}$. Translate $x_0$ to the origin and subtract the tangent
plane of $u$ there. Denote the resulting function again by $u$. On $B_r$,
$r=1/2$, we have $u(0)=0$, $Du(0)=0$ and $|Du|\leq2K$. Choose $s$ as above,
decreasing it so that $s\kappa\leq1/4$ and $4sK\leq r/16$. These choices
are independent of $x_0$.

The gradient image of $x\mapsto x+sDu(x)$ contains $B_{(1-s\kappa)r}$.
Indeed, semiconvexity gives $x\cdot Du(x)\geq-\kappa|x|^2$ by integration
on the segment from zero to $x$. For $|y|<(1-s\kappa)r$ choose
$|y|/(1-s\kappa)<r_0<r$. On $|x|=r_0$ the outward derivative of
$|x|^2/2+su(x)-x\cdot y$ is at least
$(1-s\kappa)r_0-|y|>0$. Its minimum over the closed ball is attained in
the interior, where $y=x+sDu(x)$. The stated inclusion follows. We may
therefore work on $B_{3r/4}$ in the $y$ coordinates. There
\begin{equation}\label{eq5.1}
 |DW_s(y)-y|\leq2sK,\qquad
 0<D^2W_s(y)\leq(1-s\kappa)^{-1}I\leq2I.
\end{equation}

We justify differentiating the equation. On a compact subball in the
physical variables, the continuous admissible Hessian lies in a compact
subset of the open ellipticity region. The quotient root is smooth and
concave there. Its supporting planes on a compact neighborhood of that range
give a uniformly elliptic concave extension, so interior Evans--Krylov
regularity applies locally. Difference quotients and the interior Schauder
estimates then give classical differentiability of all orders. These local
regularity constants are used only to justify differentiation. The estimates
below use the ellipticity constants on $K_s$.

Let $e$ be any fixed unit vector. Differentiating $F_s(D^2V_s)=0$ once
shows that $D^2(V_s)_e$ is tangent to the level. Differentiating again and
using $(W_s)_{ee}=1-(V_s)_{ee}$ gives
\[
 DF_s(D^2V_s):D^2(W_s)_{ee}
 =D^2F_s(D^2V_s)[D^2(V_s)_e,D^2(V_s)_e]\leq0.
\]
Thus $(W_s)_{ee}$ is a positive supersolution of a uniformly elliptic linear
equation. To obtain a lower bound independent of $e$, take $y'\perp e$,
$|y'|<r/16$. By \eqref{eq5.1},
\begin{align*}
 \int_{-r/16}^{r/16}(W_s)_{ee}(y'+te)\,dt
 &= (W_s)_e(y'+re/16)-(W_s)_e(y'-re/16)\\
 &\geq r/8-4sK\geq r/16.
\end{align*}
Integrating in $y'$ gives
$\int_{B_{r/8}}(W_s)_{ee}\,dy\geq c_n r^n$ because the entire cylinder
lies in $B_{r/8}$. By the weak Harnack inequality
\cite[Theorem~9.22]{GT2001}, for some $0<p\leq1$ one has
\[
 \left(\frac{1}{|B_{r/8}|}\int_{B_{r/8}}((W_s)_{ee})^p\,dy\right)^{1/p}
 \leq C\inf_{B_{r/8}}(W_s)_{ee}.
\]
The exponent may be decreased to at most one by H\"older's inequality.
Since $0<(W_s)_{ee}\leq2$, its $p$th power is at least
$2^{p-1}(W_s)_{ee}$. We conclude that $D^2W_s(0)\geq c_*I$ for a constant
$c_*>0$ independent of $e$ and $x_0$. Now
$(I+sD^2u(x_0))^{-1}\geq c_*I$ gives the required upper bound
$\lambda_{\max}(D^2u(x_0))\leq(c_*^{-1}-1)/s$. The prescribed lower bound,
or the automatic lower bound $-\alpha$ when $k=n$, controls the other
eigenvalues.
\end{proof}

\section{The lower bound below the top order}

The two main theorems assume $\kappa<\alpha/(n-k+1)$ for $k<n$. We record
the change that occurs at equality in the curvature argument. This is a
statement about the transformed level set.

\begin{prop}\label{prop6.1}
Suppose $k<n$ and $\kappa\geq\alpha/(n-k+1)$. For every fixed $s>0$
with $s\kappa<1$ there are finite admissible exact spectra with
$\lambda_{\min}>-\kappa$ at which $D^2F_s$ is positive on some nonzero
tangent direction.
\end{prop}

\begin{proof}
Take $a=k-1$ large entries all equal to $t^{-1}$ and put the other
$b=n-k+1\geq2$ physical entries equal to $L$. Use $P$ in
\eqref{eq3.1} and set $L_0=-\alpha/b$. At $t=0$,
$P(0,L\mathbf1)=\alpha+bL$. Its derivative in $L$ is $b$. Its derivative
in $t$ at $L_0$ is $a\sigma_2(L_0\mathbf1,\alpha)$, since the first
denominator term has order $t^2$. Here
\[
 \sigma_2(L_0\mathbf1,\alpha)
 =\binom{b}{2}L_0^2+b\alpha L_0
 =-\frac{(b+1)\alpha^2}{2b}<0.
\]
The implicit function theorem gives a smooth root $L(t)$ with
\[
 P(t\mathbf1,L(t)\mathbf1)=0,\qquad
 L'(0)=-a\sigma_2(L_0\mathbf1,\alpha)/b>0.
\]
In particular $L(t)>L_0$ for small $t>0$. For $1\leq j\leq k-1$, the
leading term of the augmented $\sigma_j$ is
$\binom{a}{j}t^{-j}>0$. The level equation then gives positivity of
$\sigma_k$ as well. Thus these finite spectra are admissible.

Vary only the finite coordinates with nonzero velocity $Z$ and
$\sum_i Z_i=0$. By symmetry this is tangent at every point in the family.
In \eqref{eq4.3} we have $U=0$. The finite-block
Hessian of $P$ tends to zero as $t\downarrow0$ since
$P(0,L)=\alpha+\sum_i L_i$. Each $P_{L_i}$ tends to one. Hence the
right-hand side of \eqref{eq4.3} tends to
$2s|Z|^2/(1+sL_0)>0$. This proves the stated failure of tangential
concavity. At $k=n$ the finite block in this calculation has dimension one,
so it has no nonzero zero-sum variation. This is precisely the additional
case handled in Lemma~\ref{lem4.1}.
\end{proof}

\section*{AI assistance declaration}
AI tools assisted with the literature search, the preparation of the English text, and the checking of parts of the argument.

\end{document}